\documentclass[12pt,reqno]{amsart}
\usepackage{amsmath}
\usepackage{amsfonts}
\usepackage{amssymb}
\usepackage[all,cmtip]{xy}           

\usepackage{bbm}
\usepackage{bbding}
\usepackage[T1]{fontenc}
\usepackage[shortlabels]{enumitem}
\usepackage{ifpdf}
\usepackage[colorlinks,final,backref=page,hyperindex]{hyperref}
\usepackage{tikz-cd}
\usepackage[active]{srcltx}
\usepackage{tikz}
\usepackage{amscd}
\usepackage{bm}
\usepackage{mathrsfs}

\makeatletter

\newtheorem{Thm}{Theorem}[section]
\newtheorem{Prop}[Thm]{Proposition}
\newtheorem{Lem}[Thm]{Lemma}
\newtheorem{Cor}[Thm]{Corollary}
\newtheorem{prop-def}[Thm]{Proposition-Definition}

\theoremstyle{definition}
\newtheorem{Def}[Thm]{Definition}

\newtheorem{Remark}[Thm]{Remark}
\newtheorem{Exam}[Thm]{Example}

\newcommand{\nc}{\newcommand}

\nc{\delete}[1]{{}}

\nc{\mlabel}[1]{\label{#1}}  
\nc{\mcite}[1]{\cite{#1}}  
\nc{\mref}[1]{\ref{#1}}  
\nc{\meqref}[1]{\eqref{#1}}  
\nc{\mbibitem}[1]{\bibitem{#1}} 

\delete{
	\nc{\mlabel}[1]{\label{#1} {{\emph{{\ }\ (#1)}}}}				 
	\nc{\mcite}[1]{\cite{#1}{{\emph{{\ }(#1)}}}}  
	\nc{\mref}[1]{\ref{#1}{{\emph{{\ }(#1)}}}}  
	\nc{\meqref}[1]{\eqref{#1}{{\emph{{\ }(#1)}}}}  
	\nc{\mbibitem}[1]{\bibitem[\bf #1]{#1}} 
}

\nc{\mrm}[1]{{\rm #1}}
\nc{\name}[1]{{\bf #1}}
\nc{\tforall}{\ \text{for all }}

\nc{\la}{\longrightarrow}
\nc{\ot}{\otimes}
\nc{\rar}{\rightarrow}

\nc{\ac}{\mathrm{\textup{!`}}}

\nc{\Mod}{\mathrm{Mod~}}
\nc{\proj}{\mathrm{proj}}
\nc{\inj}{\mathrm{inj}}
\nc{\Proj}{\mathrm{Proj}}
\nc{\Alg}{{\mathrm{Alg}}}
\nc{\bbL}{{\mathbb{L}}}
\nc{\bbR}{{\mathbb{R}}}
\nc{\bfk}{{\bf k}}
\nc{\C}{{\mathrm{C}}}
\nc{\Cone}{\mrm{Cone}}
\nc{\DA}{{\mathsf{DA}_\lambda}}
\nc{\Dif}{{{}_\lambda\!\mathfrak{Dif}}}
\nc{\Difinfty}{{{}_\lambda\!\mathfrak{Dif}_\infty}}
\nc{\DO}{{\mathsf{DO}_\lambda}}
\nc{\dg}{\mrm{dg}}
\nc{\End}{\mrm{End}}
\nc{\Ext}{\mrm{Ext}}
\nc{\Fil}{\mrm{Fil}}
\nc{\Fr}{\mrm{Fr}}
\nc{\Frob}{\mrm{Frob}}
\nc{\Gal}{\mrm{Gal}}
\nc{\GL}{\mrm{GL}}
\nc{\Hom}{\mrm{Hom}}
\nc{\Tor}{\mrm{Tor}}
\nc{\Hoch}{\mrm{Hoch}}
\nc{\HC}{\mrm{HC}}
\nc{\hsr}{\mrm{H}}
\nc{\hpol}{\mrm{HP}}
\nc{\im}{\mrm{Im}}
\nc{\K}{\mrm{K}}
\nc{\Ker}{\mrm{Ker}}
\nc{\Coker}{\mrm{Coker}}
\nc{\rad}{\mrm{rad}}
\nc{\pd}{\mrm{pd}}
\nc{\id}{\mrm{id}}
\nc{\Id}{\mrm{Id}}
\nc{\gb}{\mrm{gb}}
\nc{\fab}{\mrm{fab}}
\nc{\findim}{\mrm{findim}}
\nc{\gldim}{\mrm{gldim}}

\nc{\Irr}{\mrm{Irr}}
\nc{\incl}{\mrm{incl}}
\nc{\length}{\mrm{length}}
\nc{\NLSW}{\mrm{NLSW}}
\nc{\Lie}{\mrm{Lie}}
\nc{\mchar}{\rm char}
\nc{\mpart}{\mrm{part}}
\nc{\ql}{{\QQ_\ell}}
\nc{\qp}{{\QQ_p}}
\nc{\rank}{\mrm{rank}}
\nc{\thick}{\mrm{thick}}
\nc{\rcot}{\mrm{cot}}
\nc{\rdef}{\mrm{def}}
\nc{\rdiv}{{\rm div}}
\nc{\rmH}{ {\mathrm{H}}}
\nc{\rmP}{ {\mathrm{P}}}
\nc{\rmB}{ {\mathrm{B}}}
\nc{\rmp}{ {\mathrm{p}}}
\nc{\rmb}{ {\mathrm{b}}}
\nc{\rtf}{{\rm tf}}
\nc{\rtor}{{\rm tor}}
\nc{\res}{\mrm{res}}
\nc{\Sh}{{\mathrm{Sh}}}
\nc{\SL}{\mrm{SL}}
\nc{\Spec}{\mrm{Spec}}
\nc{\sg}{{\mathrm{sg}}}
\nc{\sgn}{{\mathrm{sgn}}}
\nc{\tor}{\mrm{tor}}
\nc{\Tr}{\mrm{Tr}}
\nc{\tr}{\mrm{tr}}
\nc{\wt}{\mrm{wt}}
\nc{\op}{\mrm{op}}

\nc{\cpx}[1]{#1^{\bullet}}

\nc{\MAA}{{\mathbb A}}   \nc{\BB}{{\mathbb B}}
\nc{\CC}{{\mathbb C}}    
\nc{\DD}{{\mathbb D}}   \nc{\EE}{{\mathbb E}}
\nc{\FF}{{\mathbb F}}   \nc{\GG}{{\mathbb G}}
\nc{\HH}{ \mathrm{HH}}   \nc{\LL}{{\mathbb L}}
\nc{\NN}{{\mathbb N}}   \nc{\PP}{{\mathbb P}}
\nc{\QQ}{{\mathbb Q}}   \nc{\RR}{{\mathbb R}}
\nc{\TT}{{\mathbb T}}   \nc{\VV}{{\mathbb V}}
\nc{\ZZ}{{\mathbb Z}}   \nc{\TP}{\widetilde{P}}
\nc{\m}{{\mathbbm m}}   \nc{\MSS}{{\mathbb S}}

\nc{\cala}{{\mathcal A}}    \nc{\calc}{{\mathcal C}}
\nc{\cald}{\mathcal{D}}     \nc{\cale}{{\mathcal E}}
\nc{\calf}{{\mathcal F}}    \nc{\calg}{{\mathcal G}}
\nc{\calh}{{\mathcal H}}    \nc{\cali}{{\mathcal I}}
\nc{\call}{{\mathcal L}}    \nc{\calm}{{\mathcal M}}
\nc{\caln}{{\mathcal N}}    \nc{\calo}{{\mathcal O}}
\nc{\calp}{{\mathcal P}}    \nc{\calr}{{\mathcal R}}
\nc{\cals}{{\mathcal S}}    \nc{\calt}{{\mathcal T}}
\nc{\calv}{{\mathcal V}}    \nc{\calw}{{\mathcal W}}
\nc{\calx}{{\mathcal X}}

\nc{\fraka}{{\mathfrak a}}
\nc{\frakb}{\mathfrak{b}}
\nc{\frakg}{{\frak g}}
\nc{\frakl}{{\frak l}}
\nc{\fraks}{{\frak s}}
\nc{\frakB}{{\frak B}}
\nc{\frakm}{{\frak m}}
\nc{\frakM}{{\frak M}}
\nc{\frakp}{{\frak p}}
\nc{\frakW}{{\frak W}}
\nc{\frakX}{{\frak X}}
\nc{\frakS}{{\frak S}}
\nc{\frakA}{{\frak A}}
\nc{\frakC}{{\frak{C}}}
\nc{\frakx}{{\frakx}}
\nc{\frakt}{{\mathfrak{T}}}

\nc{\vspa}{\vspace{-.1cm}}
\nc{\vspb}{\vspace{-.2cm}}
\nc{\vspc}{\vspace{-.3cm}}
\nc{\vspd}{\vspace{-.4cm}}
\nc{\vspe}{\vspace{-.5cm}}

\nc{\ra}{\rightarrow}
\nc{\laa}{\leftarrow}
\nc{\lra}{\longrightarrow}
\nc{\lraf}[1]{\stackrel{#1}{\lra}}
\nc{\raf}[1]{\stackrel{#1}{\ra}}
\nc{\laf}[1]{\stackrel{#1}{\laa}}

\nc{\D}[1]{\mathrm{D}(#1)}
\nc{\Db}[1]{\mathrm{D}^b(#1)}

\nc{\Kb}[1]{\mathrm {K}^b(#1)}

\nc{\per}{\mathsf {per}}
\nc{\modcat}[1]{\ensuremath{#1\text{{-}mod}}}
\nc{\Modcat}[1]{\ensuremath{\text{{#1\text{-}Mod}}}}
\nc{\pmodcat}[1]{\ensuremath{#1\text{{-}proj}}}
\nc{\imodcat}[1]{\ensuremath{#1\text{{-}inj}}}

\nc{\Sg}{\mathrm{D}^b_{\mathrm{sg}}}
\nc{\Gdef}{\mathrm{D}^b_{\mathrm{def}}}
\nc{\Res}{\mathrm{Res}}
\nc{\Gproj}{\mathrm{Gproj}}
\nc{\fGd}[1]{\mathrm{D}^b_{\rm fGd}(#1)}

\nc{\li}[1]{\textcolor{red}{#1 }}
\nc{\lir}[1]{\textcolor{red}{\underline{Li:}#1 }}
\nc{\gd}[1]{\textcolor{purple}{#1 }}
\nc{\kai}[1]{\textcolor{blue}{#1}}

\begin{document}
\title[Auslander bounds for bounded extensions]{Auslander bounds for bounded extensions of finite dimensional algebras}

\author{Xiaoxiao Xu and Guodong Zhou}

\address{Xiaoxiao Xu, School of Mathematical Sciences, East China Normal University, Shanghai 200241, China}
\email{52275500015@stu.ecnu.edu.cn}
\address{Guodong Zhou, School of Mathematical Sciences,  Key Laboratory of MEA (Ministry of Education), Shanghai Key Laboratory of PMMP,  East China Normal University, Shanghai 200241, China}
\email{gdzhou@math.ecnu.edu.cn}

\date{\today}

\begin{abstract}
 Auslander bounds quantify the uniformity of eventual Ext-vanishing and are closely related to several homological conjectures. We investigate the behavior of global and finitistic Auslander bounds under bounded extensions of finite-dimensional algebras. We first establish a formula relating the Auslander bounds of modules and complexes, thereby answering a question of Soto Levins in the case of finite-dimensional algebras. For a bounded extension $B\subset A$, we establish two-sided inequalities comparing the Auslander bounds of $A$ and $B$ and deduce that finiteness of both the global and finitistic Auslander bounds is preserved in both directions. As applications, we obtain sharp estimates for triangular matrix algebras and strengthen an existing result on arrow removal. Finally, we prove that the (generalized) Auslander-Reiten condition and Gorenstein symmetry are invariant under bounded extensions.
\end{abstract}

\subjclass[2020]{
16E10   
16E30   
16E65   
16D20   
}

\keywords{Auslander condition, bounded extension, finitistic Auslander bound, Gorenstein symmetry, Auslander-Reiten condition.\\
\text{      } *Corresponding author}

\maketitle

\vspace{-.7cm}

 \tableofcontents

\vspace{-.7cm}

\allowdisplaybreaks

\section*{Introduction} 
The study of Auslander bounds grew out of Auslander's conjecture on the uniformity of eventual Ext-vanishing over Artin algebras. Following the counterexamples of Jorgensen and \c{S}ega~\cite{JS04}, Christensen and Holm~\cite{CH10} investigated the homological properties of rings satisfying the Auslander condition. In~\cite{Wei11}, Wei introduced Auslander bounds as a numerical measure of this uniformity and explored their connections with some homological conjectures.

The comparison of Auslander bounds for related algebras offers a way to reduce finiteness questions to simpler cases. Such comparisons have been studied by~\cite{Wei18} in the context of derived equivalences and more recently, by Wu and Wei~\cite{WW26} in the context of recollements and arrow removal.

The case of single arrow removal is particularly relevant here, since it gives rise to a split bounded extension. The study of bounded extensions grew out of the work of Cibils, Lanzilotta, Marcos and Solotar~\cite{CLMS22} on Han's conjecture. For an inclusion $B\subset A$, the quotient bimodule $A/B$ provides a means of comparing the two algebras. MacQuarrie and dos Reis Naves~\cite{MN24} showed that finiteness of the finitistic dimension descends from $A$ to $B$ whenever $A/B$ has finite projective dimension as a $B$-$B$-bimodule. In a bounded extension, $A/B$ also satisfies tensor nilpotence and Tor-vanishing conditions. Under these additional hypotheses, Qin, Xu, Zhang and Zhou~\cite{QXZZ24} proved that finiteness of the finitistic dimension passes in both directions and extended this approach to several other homological conjectures. Then we have the following question.

Given a bounded extension $B\subset A$, how do the global and finitistic Auslander bounds of $A$ compare with those of $B$? In particular, is the finiteness of each bound preserved in both directions even when the extension does not split?

We address this question for finite dimensional algebras over a field by working with the derived adjoints of restriction. 
Soto Levins introduced an Auslander bound for complexes and asked when it agrees with the module bound~\cite{Levins26}. We first answer both parts of Soto Levins's question~\cite[Question 4.7]{Levins26} for finite dimensional algebras by establishing a formula relating the Auslander bounds of modules to those of complexes.

\begin{Thm}[Theorem~\ref{B-b-modules}]
     For $0\neq X^\bullet\in \Db{\Lambda}$, set $s=s_X$ and let $P^\bullet\rightarrow X^\bullet$ be a bounded above projective resolution. Then
    $$\rmB_\Lambda(X^\bullet)=\sup_{\substack{V\in \modcat \Lambda \\ \rmP_\Lambda(X^\bullet, V)<+\infty}} \rmP_\Lambda(X^\bullet, V)=s+\rmb_\Lambda(C^{-s}(P^\bullet)).$$
     More generally, for every $m\geq s$, $\max\{m,\rmB_\Lambda(X)\}=m+\max\{0,\rmb_\Lambda(C^{-m}(P^\bullet))\}.$
    In particular, for $U\in \modcat \Lambda$, we have $\rmB_\Lambda(U)=\rmb_\Lambda(U)$.
\end{Thm}

We exhibit a nonsplit bounded extension for which both bounds decrease on passing from $B$ to $A$. We also prove that the Auslander condition and the uniform Auslander condition are invariant under bounded extensions.

\begin{Thm}[Theorem~\ref{mainthm}]\label{Thm-B}
 For a bounded extension $B\subset A$,
 \begin{align*}
     \gb(A)&\leq \max \{\tau, \gb(B)\},\ \ \ \  \gb(B)\leq\max\{d-1, h+\gb(A)\};\\
  \fab(A)&\leq \max \{\tau, \fab(B)\},\ \ \fab(B)\leq\max\{d-1, h+\fab(A)\}.
 \end{align*}
  In particular, finiteness of each invariant is equivalent on the two sides. \\
  Moreover, if $B\subset A$ admits an algebra retraction, then 
  $$\gb(B)\leq\gb(A)\leq\max\{\tau,\gb(B)\}; \ \ \fab(B)\leq\fab(A)\leq\max\{\tau,\fab(B)\}. $$
\end{Thm}

As applications, we obtain sharp estimates for triangular matrix algebras and strengthen the comparison of Wu and Wei~\cite{WW26} for single arrow removal.

We next return to the homological conjectures that motivated the study of Auslander bounds. Our result on the Auslander-Reiten condition remove the additional hypotheses in~\cite{QXZZ24} extends to the generalized Auslander-Reiten condition.
And we compare the left and right self-injective dimension of the two algebras. 

\begin{Thm}[Theorem~\ref{AR-conjecture} and Theorem~\ref{GS-conjecture}]\label{Thm-C}
    Let $B\subset A$ be a bounded extension. 
    \begin{enumerate}
        \item[(1)] For each integer $n\geq0$, $A$ satisfies $(\mathrm{AR_n})$ if and only if $B$ does. In particular, both the classical and the generalized Auslander-Reiten conditions are invariant under bounded extension.
        \item[(2)] The left self-injective dimension of $A$ is finite if and only if of $B$ is finite, and the same holds on the right. Consequently, $A$ satisfies Gorenstein symmetry if and only if $B$ does.  
    \end{enumerate}
\end{Thm}

The paper is organized as follows. Section~\ref{preliminaries} recalls the definitions and basic properties of bounded extensions and Auslander bounds. Section~\ref{Auslander-bounds-for-complexes} relates the Auslander bounds of modules and complexes. Section~\ref{Auslander-bounds-for-bounded-extensions} establishes comparisons of Auslander bounds for individual complexes and modules and proves Theorem~\ref{Thm-B}. Section~\ref{Applications} establishes comparison results for triangular matrix algebras and arrow removal. Section~\ref{homological-conjectures} proves Theorem~\ref{Thm-C} on the Auslander-Reiten condition and Gorenstein symmetry.

\section{Preliminaries}\label{preliminaries}

Throughout, $\bfk$ is an arbitrary field and all algebras are finite dimensional unital $\bfk$-algebras. All modules are finitely generated unless specified otherwise. We write $\modcat \Lambda$ for the categories of finitely generated left $\Lambda$-modules. All Auslander bounds and finitistic dimensions are taken on the left. We identify $\Lambda$-$\Lambda$-module with left modules with $\Lambda^e=\Lambda\otimes_{\bfk}\Lambda^{op}$.

For a left $\Lambda$-module $X$, we denote its left projective and injective dimensions by $\pd_{\Lambda}X$ and $\id_{\Lambda}X$, respectively. And denote right projective and injective dimensions by $\pd_{\Lambda^{op}}X$ and $\id_{\Lambda^{op}}X$, respectively.  We write $\Omega_{\Lambda}^nX$ and $\Omega_{\Lambda}^{-n}X$ for its $n$-th syzygy and cosyzygy, taken from minimal projective resolutions and minimal injective coresolution, ans put $\Omega_\Lambda^0X=X$.
The duality $D=\Hom_\bfk(-,\bfk)$ interchanges finitely generated left and right modules.
We use $\sup\varnothing=-\infty$, take $\pd 0=-\infty$. We write $\mathbb{N}_0=\{0,1,2,\cdots\}$.

We write $\Db \Lambda=\Db{\modcat \Lambda}$ for the bounded derived category over $\modcat \Lambda$. A module is identify with the corresponding stalk complex concentrated in degree zero. For any $X^\bullet, Y^\bullet\in \Db\Lambda$ and $i\in\mathbb Z$, 
    $$\Ext_\Lambda^i(X^\bullet, Y^\bullet):=\Hom_{\Db\Lambda}(X^\bullet, Y^\bullet[i])\cong\rmH^i(\RR\Hom_\Lambda(X^\bullet, Y^\bullet)).$$
For $M,N\in \modcat\Lambda$ this definition agrees with the classical Ext groups in nonnegative degrees and gives zero in negative degrees. Thus, we use the same notation for Ext groups of modules and complexes, with the convention that $\Ext_\Lambda^i(M,N)=0$ for all $i<0$.

In this section, we first recall the notion of bounded extensions of finite dimensional algebras.

Let $B$ be a finite dimensional $\bfk$-algebra and $M$ be a $B$-$B$-bimodule. Define $M^{\otimes_B0}=B$ and $M^{\otimes_B{i+1}}=M\otimes_B M^{\otimes_Bi }$ for $i\ge 0$. We say that $M$ is \emph{$B$-tensor nilpotent} if  $M^{\otimes_B p}=0$ for some $p\ge 1$.

\begin{Def}[{\cite{CLMS22, QXZZ24}}]\label{def-bound-exten} An extension $B\subset A$ of finite dimensional algebras is called bounded if
\begin{itemize}
\item[$(1)$] $A/B$ is $B$-tensor nilpotent;

\item[$(2)$] $A/B$ has finite projective dimension as a $B$-$B$-bimodule;

\item[$(3)$] $\Tor_i^B(A/B, (A/B)^{\otimes_B j})=0$ for all $i, j\geq 1$.

\end{itemize}
\end{Def}

We have the short exact sequence of $B$-$B$-bimodules
\begin{equation}\label{eq:sesbasic}
0\longrightarrow B \longrightarrow A \longrightarrow A/B \longrightarrow 0 
\end{equation}
 Every projective bimodule is projective on each side. Thus $\pd_{B^{op}}A<\infty$ and $\pd_BA<\infty$.

\begin{Lem}[{\cite[Lemma 3.2]{OPS19}}]
    Let $B\subset A$ be an extension of finite dimensional algebras. If $\pd_B A<\infty$ and $\pd_{B^{op}}A<\infty$, then there is an adjoint triple
$$\xymatrix@!=10pc{ \Db{A} \ar[r]^{R=\Res^A_B=_BA\otimes _A-} & \Db{ B} \ar@<-4ex>[l]_{F=A\otimes _B^{\mathbb{L}}-}
\ar@<+4ex>[l]_{G=\RR\Hom_B(A,-)} }.
$$
\end{Lem}

We use $R$ also for restriction on module categories. The following facts allow us to identify several derived tensor products with ordinary, keeping track of the bimodule structures.

\begin{Lem}[{\cite[Lemma 2.1]{QXZZ24}}]\label{derived-ordinary-tensor}
Let $A$, $B$ and $C$ be finite dimensional algebras, $M$ be an $A$-$B$-bimodule and $N$ be a $B$-$C$-bimodule.
If $\Tor _i^B(M,N)=0$ for any $i>0$, then $M\otimes _B^{\mathbb{L}}N\cong M\otimes _BN$ in $\Db{A\otimes_{\bfk}C^{\rm op}}$.
\end{Lem}

\begin{Lem}[{\cite[Lemma 2.3]{QXZZ24}}]\label{lem-ring-extension-tor}
Let $B\subset A$ be an extension of finite dimensional algebras.
If $\Tor _i^B(A/B, (A/B)^{\otimes _Bj})=0$ for each $i,j\geq 1$, then the following statements hold:
\begin{itemize}
\item[$(1)$] $\Tor _i^B(A, A)=0$ for each $i\geq 1$;

\item[$(2)$] $\Tor _i^B((A/B)^{\otimes _Bj}, A)=0$ for each $i,j\geq 1$;

\item[$(3)$] $\Tor _i^B(A, (A/B)^{\otimes _Bj}\otimes _BA)=0$ for each $i,j\geq 1$.

\end{itemize}
\end{Lem}

\begin{Cor}\label{derivedtensor}
    Let $B\subset A$ be a bounded extension, then we the following isomorphisms:
    \begin{itemize}
\item[$(1)$] $(A/B)^{\otimes_B^{\LL}j}\cong (A/B)^{\otimes_Bj}$, for $j\geq1$;

\item[$(2)$] $A\otimes_B^{\LL}(A/B)^{\otimes_B^{\LL}j}\otimes_B^{\LL}A\cong A\otimes_B (A/B)^{\otimes_Bj}\otimes_BA$ in $\Db{A^e}$, for $j\geq0$;

\end{itemize}
\end{Cor}

A functor $T:\mathcal{B}\rightarrow \mathcal{C}$ between abelian categories
is called a   $t$-\textit{eventually homological isomorphism}
if there is an integer $t$ such that
for every $j > t$, the induced homomorphism
 $\Ext ^j _{\mathcal{B}}(X, Y ) \to \Ext ^j _{\mathcal{C}}(T(X), T(Y) )$ is an isomorphism
for all objects $X, Y\in \mathcal{B}$.
This notion was introduced in \cite{PSS14} and has been  used widely
to reduce homological
properties of algebras \cite{ GPS21, PSS14, QS23}.

\begin{Thm}[{\cite[Theorem 2.10]{QXZZ24}}]\label{t-eventually}
    Let $B\subset A$ be a bounded extension. Then the functor $\Res_B^A:\modcat A\rightarrow \modcat B$ is a $t$-eventually homological isomorphism for some integer $t$.
\end{Thm}

Now, we recall the definitions of the Auslander bounds for modules used throughout this paper; see \cite{Wei11, WW26, Levins26}.

\begin{Def}\label{def:bound}
Let $U,V\in \modcat \Lambda$, write
$$
 \rmp_\Lambda(U,V)=\sup\{i\ge0\mid \Ext_\Lambda^i(U,V)\ne0\},\qquad
 \rmb_\Lambda(U)=\sup_{\substack{V\in\modcat \Lambda\\p_\Lambda(U,V)<+\infty}} \rmp_\Lambda(U,V).
$$
 The global and finitistic Auslander bounds are
$$
 \gb(\Lambda)=\sup_{U\in \modcat \Lambda} \rmb_\Lambda(U),\qquad
 \fab(\Lambda)=\sup_{\substack{U\in \modcat \Lambda\\ b_\Lambda(U)<\infty}} \rmb_\Lambda(U).
$$
The Auslander condition $\mathrm{(AC)}$ means that $\rmb_\Lambda(U)<+\infty$ for every $U$. The uniform Auslander condition $(\mathrm{UAC})$ means that $\gb(\Lambda)<+\infty$.
\end{Def}

\begin{Remark}\label{basic-facts}
We will using the following facts.
\begin{enumerate}

    \item  We have $\rmb_\Lambda(0)=-\infty$, whereas $\rmp_\Lambda(U,D\Lambda)=0$ for $U\neq0$, so $\rmb_\Lambda(U)\geq0$ in the latter case. If $\pd_\Lambda U<+\infty$, then $\rmb_\Lambda(U)=\pd_\Lambda U$. Hence, one has $\findim(\Lambda)\leq\fab(\Lambda)\leq\gb(\Lambda),$
     where $\findim(\Lambda)$ is the supremum of finite projective dimensions in $\modcat\Lambda$.
    Moreover, $\fab(\Lambda)=\gb(\Lambda)$ whenever $\Lambda$ satisfies the Auslander Condition \cite{WW26}. 
    
    \item If $\gldim(\Lambda)<\infty$, then $\findim(\Lambda)=\gldim(\Lambda)=\gb(\Lambda)=\fab(\Lambda).$

    \item For finite dimensional algebras $\Lambda, \Gamma$, every module over $\Lambda\times\Gamma$ is a pair $(X,Y)$, and $\Ext$ is computed componentwise. Consequently,
    $$\rmb_{\Lambda\times\Gamma}((X,Y))=\max\{\rmb_\Lambda(X),\rmb_\Gamma(Y)\}.$$
    Therefore,
    $$\gb(\Lambda\times\Gamma)=\max\{\gb(\Lambda),\gb(\Gamma)\}, \ \ \fab(\Lambda\times\Gamma)=\max\{\fab(\Lambda),\fab(\Gamma)\},$$
\end{enumerate}
\end{Remark}

\section{Auslander bounds for complexes}\label{Auslander-bounds-for-complexes}
 A. J. Soto Levins introduced the Auslander bounds for complexes. In this section, we establish the equality $\rmb_\Lambda(U)=\rmB_\Lambda(U)$ for every finite dimensional algebra $\Lambda$ and every finitely generated module $U$.  
    For $0\neq X^\bullet\in \Db{\Lambda}$, set
    $$ s_X=-\inf \rmH (X^\bullet)=-\inf\{i\ |\ \rmH^i(X^\bullet)\neq0\}, \  \
    t_X=\sup \rmH (X^\bullet)=\sup \{i\ | \ \rmH^i(X^\bullet)\neq 0\}).$$   
    For a complex $T^\bullet$, write
    $$C^j(T^\bullet)=\Coker(d_T^{j-1}:T^{j-1}\rightarrow T^j),\ \ Z^j(T^\bullet)=\Ker(d_T^j:T^j\rightarrow T^{j+1}).$$
\begin{Def}\cite[Definition 3.1]{Levins26}\label{bound-of-complex}
    For $X^\bullet,Y^\bullet\in \Db{\Lambda}$ with $Y^\bullet\neq0$, define 
    \begin{align*}
    \rmP_\Lambda(X^\bullet, Y^\bullet)&=\sup\{i\in \mathbb Z\ | \ \Ext_\Lambda^{i+t_Y}(X^\bullet, Y^\bullet)\neq 0 \} =\sup\rmH(\RR\Hom_\Lambda(X^\bullet, Y^\bullet))-t_Y.
    \end{align*}
     We set $\rmP_\Lambda(X^\bullet, 0)=-\infty$.
   The Auslander bound of $X^\bullet$ is
    $$\rmB_\Lambda(X^\bullet)=\sup_{\substack{Y^\bullet \in \Db{\Lambda}\  \\  \rmP_\Lambda(X^\bullet, Y^\bullet)<\infty}} \rmP_\Lambda(X^\bullet, Y^\bullet).$$
     Here suprema are taken in $\mathbb Z\cup \{-\infty, +\infty\}$. In particular, $\rmB_\Lambda(0)=-\infty$.
\end{Def}

\begin{Remark}
We have $\rmP_\Lambda(U,V)=\rmp_\Lambda(U,V)$ for modules.
  Recall \cite{AF91} the projective dimension of a complex defined as 
    $\pd_\Lambda(X^\bullet)=\sup\{n\in \mathbb Z\ | \ \Ext_\Lambda^{n}(X^\bullet, Y)\neq 0 \ \text{for some module $Y$}\}.$
  If $\pd_\Lambda X^\bullet<\infty$, then $\pd_\Lambda X^\bullet=\rmB_\Lambda(X^\bullet)$.
\end{Remark}
\begin{Lem}[{Compare with \cite[Lemma 3.3]{Levins26}}]\label{key-proof-below-Thm}
    Let $0\neq X^\bullet, Y^\bullet\in \Db{\Lambda}$. Choose a bounded above projective resolution $P^\bullet \simeq M$ a and a bounded below injective resolution $N\simeq I^\bullet$ . Then for $n\geq t_Y, m\geq s_X$, there are isomorphisms
    $$\Ext_\Lambda^{i+n}(X^\bullet,Y^\bullet)\cong\Ext_\Lambda^i(X^\bullet,Z^n(I^\bullet)), \ i>s_X,$$
    $$\Ext^i_\Lambda(X^\bullet, Y^\bullet)\cong \Ext_\Lambda^{i-m}(C^{-m}(P^\bullet),Y^\bullet),\ i>t_Y+m.$$
\end{Lem}

\begin{proof}
   By taking the canonical truncations of $X^\bullet$ and $Y^\bullet$, we may assume that $X^j=0$ for $j<-s_X$ and $Y^j=0$ for $j>t_Y$.

   Since $n\geq t_Y$, we have $\sigma_{\geq n}I^\bullet\cong Z^n(I^\bullet)[-n]$. The brutal truncation of $I^\bullet$ yields a distinguished triangle
   $$Z^n(I^\bullet)[-n]\rightarrow Y^\bullet\rightarrow J^\bullet\rightarrow Z^n(I^\bullet)[-n+1] $$
   where $J^\bullet=\sigma_{>n}I^\bullet$ is a bounded complex of injective modules concentrated in degrees at most $n-1$. Since $X^\bullet$ is concentrated in degrees at least $-s_X$, we have 
   $\Ext_\Lambda^j(X^\bullet,J^\bullet)=0$ for $j\geq s_X+n.$ 
   Applying $\Hom_{\Db \Lambda}(X^\bullet,-)$, we obtain
   $$\Ext_\Lambda^{i+n}(X^\bullet,Y^\bullet)\cong\Ext_\Lambda^{i+n}(X^\bullet,Z^n(I^\bullet)[-n])\cong\Ext_\Lambda^i(X^\bullet,Z^n(I^\bullet)),\ \ i>s_X.$$
   Similarly, since $m\geq s_X$, the brutal truncation of $P^\bullet$ yields a distinguished triangle 
   $$Q^\bullet\rightarrow X^\bullet\rightarrow C^{-m}(P^\bullet)[m] \rightarrow Q^\bullet[1]$$
   where $Q^\bullet=\sigma_{>-m}P^\bullet$ is a bounded complex of projective modules concentrated in degrees at least $1-m$. Since $Y^\bullet$ is concentrated in degrees at most $t_Y$, we have $\Ext_\Lambda^j(Q^\bullet, Y^\bullet)=0$ for $j\geq t_Y+m$. Applying $\Hom_{\Db \Lambda}(-,Y^\bullet)$, we obtain 
   $$\Ext_\Lambda^j(X^\bullet, Y^\bullet)\cong\Ext_\Lambda^i(C^{-m}(P^\bullet)[-m],Y^\bullet)\cong\Ext_\Lambda^{i-m}(C^{-m}(P^\bullet),Y^\bullet)\ \ i>t_Y+m.$$
\end{proof}

\begin{Cor}
   Under the assumptions of Lemma~\ref{key-proof-below-Thm}, for $i>m+n$ one has
    $$\Ext_\Lambda^i(X^\bullet, Y^\bullet)\cong\Ext_\Lambda^{i-n}(X^\bullet, Z^n(I^\bullet))\cong \Ext_\Lambda^{i-m-n}(C^{-m}(P^\bullet),Z^n(I^\bullet)).$$
\end{Cor}

\begin{Thm}\label{B-b-modules}
    For $0\neq X^\bullet\in \Db{\Lambda}$, set $s=s_X$ and let $P^\bullet\rightarrow X^\bullet$ be a bounded above projective resolution. Then
    $$\rmB_\Lambda(X^\bullet)=\sup_{\substack{V\in \modcat \Lambda \\ \rmP_\Lambda(X^\bullet, V)<+\infty}} \rmP_\Lambda(X^\bullet, V)=s+\rmb_\Lambda(C^{-s}(P^\bullet)).$$
     More generally, for every $m\geq s$, $\max\{m,\rmB_\Lambda(X)\}=m+\max\{0,\rmb_\Lambda(C^{-m}(P^\bullet))\}.$
    In particular, for $U\in \modcat \Lambda$, we have $\rmB_\Lambda(U)=\rmb_\Lambda(U)$.
\end{Thm}

\begin{proof}
     Denote $\mathbb S=\{V\in \modcat \Lambda\ |\ \rmP_\Lambda(X^\bullet, V)<+\infty\}$ and $\lambda=\sup_{V\in\mathbb S}\rmP_\Lambda(X^\bullet, V)$.
    Clearly, $\lambda\leq \rmB_\Lambda(X^\bullet)$.
    The injective cogenerator $D\Lambda$ gives $\Ext_\Lambda^i(X^\bullet, D\Lambda)\cong D\rmH^{-i}(X^\bullet).$
    Hence $\rmP_\Lambda(X^\bullet, D\Lambda)=s$, so $\mathbb S$ is nonempty and $s\leq\lambda$.

    For $0\neq Y^\bullet\in \Db{\Lambda}$ with $\alpha=\rmP_\Lambda(X^\bullet, Y^\bullet)<+\infty$. If $\alpha\leq s$, then $\alpha\leq \lambda$, including the case $\alpha=-\infty$. Now, suppose $\alpha>s$. By Lemma~\ref{key-proof-below-Thm}, take a bounded below injective resolution $Y^\bullet\simeq I^\bullet$, for every $i>s$ we have
    $$\Ext_\Lambda^i(X^\bullet,Z^{t_Y}(I^\bullet))\cong \Ext_\Lambda^{i+t_Y}(X^\bullet, Y^\bullet).$$
    The right side is nonzero at $i=\alpha$ and zero for all $i>\alpha$.
    Thus $Z^{t_Y}(I^\bullet)\neq 0$ and $\rmP_\Lambda(X^\bullet, Z^{t_Y}(I^\bullet))=\alpha$. Taking the supremum over all such $Y^\bullet$ gives $\rmB_\Lambda(X^\bullet)\leq \lambda$. Hence $\rmB_\Lambda(X^\bullet)=\lambda.$

    Now fix $m\geq s$. By Lemma~\ref{key-proof-below-Thm}, for every nonzero $V\in \modcat \Lambda$,
    $$\Ext_\Lambda^{i+m}(X^\bullet, V)\cong \Ext_{\Lambda}^i(C^{-m}(P^\bullet),V), \ i>0.$$
    Thus, if $\rmP_\Lambda(X^\bullet, V)<+\infty$ if and only if $\rmp_\Lambda(C^{-m}(P^\bullet), V)<+\infty$. If $\rmp_\Lambda(C^{-m}(P^\bullet),V)>0$, then $\rmP_\Lambda(X^\bullet, V)=m+\rmp_\Lambda(C^{-m}(P^\bullet),V)$ including the case $\rmp_\Lambda(C^{-m}(P^\bullet),V)=+\infty$. If $\rmp_\Lambda(C^{-m}(P^\bullet),V)\leq0$, then $\rmP_\Lambda(X^\bullet,V)\leq m.$ In either case,
   $$\max\{m,\rmP_\Lambda(X^\bullet, V)\}=m+\max\{0,\rmp_\Lambda(C^{-m}(P^\bullet),V)\}.$$ 
   Taking supremum over the nonempty class $\mathbb S$ and using $\rmB_\Lambda(X^\bullet)=\lambda$, we have
   \begin{align*}
        \max\{m, \rmB_\Lambda(X^\bullet)\}&=\sup_{V\in \mathbb S}\max\{m, \rmP_\Lambda(X^\bullet, V)\}\\
        &=m+\max\{0, \sup_{V\in \mathbb S}\rmp_\Lambda(C^{-m}(P^\bullet), V)\}\\
        &=m+\max\{0,\rmb_\Lambda(C^{-m}(P^\bullet))\}
    \end{align*}
     For $m=s$, the natural inclusion
     $0\neq \rmH^{-s}(X^\bullet)\cong \rmH^{-s}(P^\bullet )\hookrightarrow C^{-s}(P^\bullet),$
     shows that $C^{-s}(P^\bullet)\neq 0$. Thus $\Hom_\Lambda(C^{-s}(P^\bullet), D\Lambda)\neq 0$ and all positive Ext groups vanish. It follows that $\rmb_\Lambda(C^{-s}(P^\bullet))\geq\rmp_\Lambda(C^{-s}(P^\bullet),D\Lambda)=0$.
    Since $\rmB(X^\bullet)\geq s$, we have $\rmB_\Lambda(X^\bullet)=s+\rmb_\Lambda(C^{-s}(P^\bullet)).$
     For a nonzero module $U$, we have $s=0$ and $C^0(P^\bullet)\cong U$ for any projective resolution of $U$ concentrated in nonpositive degrees, Thus $\rmB_\Lambda(U)=\rmb_\lambda(U)$. For $U=0$, both bounds are $-\infty$.
\end{proof}

\begin{Remark}
    This answers both parts of \cite[Question 4.7]{Levins26} for finite dimensional algebras. Our proof relies on existence of a finitely generated injective cogenerator, hence does not extend directly to arbitrary noetherian ring. In fact, the equality $\rmB_R(U)=\rmb_R(U)$ need not hold for a finitely generated module $U$ over a noetherian ring $R$. For instance, as shown in \cite[Example 4.6]{Levins26}, the residue field of a non-Cohen-Macaulay noetherian local ring has module bound $-\infty$ and complex bound equal to the depth of the ring. 
\end{Remark}

\begin{Cor}
For every finite dimensional algebra $\Lambda$,
$$\gb(\Lambda)=\sup_{0\neq X^\bullet\in \Db{\Lambda}}(\rmB_\Lambda(X^\bullet)+\inf\rmH(X^\bullet)),$$
$$\fab(\Lambda)=\sup_{\substack{0\neq X^\bullet\in \Db{\Lambda}\\ \rmB_\Lambda(X^\bullet)<+\infty}}(\rmB_\Lambda(X^\bullet)+\inf\rmH(X^\bullet)),$$
\end{Cor}

\begin{proof}
    For $0\neq X^\bullet\in \Db \Lambda$, let $P^\bullet\rightarrow X^\bullet$ be a bounded above projective resolution. By Theorem~\ref{B-b-modules}, $\rmB_\Lambda(X^\bullet)+\inf\rmH(X^\bullet)=\rmb_\Lambda(C^{-s_X}(P^\bullet))$ and the two bounds are finite simultaneously. Conversely, every nonzero module $U\in\modcat \Lambda$, viewed as a stalk complex concentrated in degree zero satisfies $\rmB_\Lambda(U)+\inf\rmH(U)=\rmb_\Lambda(U)$. Both equalities now follow by taking the respective suprema.
\end{proof}

\section{Auslander bounds for bounded extensions}\label{Auslander-bounds-for-bounded-extensions}
In this section, we assume that $B\subset A$ be bounded extension of finite dimensional algebras unless otherwise specified. We compare the global and finitistic Auslander bounds of $A$ with $B$. We first establish comparisons of Auslander bounds for individual complexes and modules via restriction induction functors.
Write $M=A/B$, $M_j=M^{\otimes_B j}$, $M_p=0,p\geq2$ and 
$$r=\pd_{B^{op}}A,\ \ \ell=\pd_BA,\ \ h=r+\ell$$
$$d_j=\pd_{B^e}M_j\ (1\leq j<p),\ \ d_1=d, \ \ \tau=\max\{d_j+j\ |\ 1\leq j< p\}$$

\begin{Lem}\label{length}
For $2\leq j<p$ one has $d_j\leq 2d$. For $1\leq j<p$, the $A$-$A$-bimodule $C_j=A\otimes_BM_j\otimes_BA$ has $\pd_{A^e}C_j\leq d_j$. Let $K=\Ker(\mu:A\otimes_BA\rightarrow A)$, where $\mu$ is multiplication, then 
\begin{equation}\label{eq:optimal}
\pd_{A^e}K\leq \tau-1, \ \ \ \ \ 
\tau\leq T(d,p)=
 \begin{cases}
 d+1,&p=2,\\
 2d+p-1,&p\ge3.
 \end{cases}
\end{equation}.
\end{Lem}

\begin{proof}
    Let $P^\bullet\rightarrow M$ be a projective resolution of $B^e$-modules in degree $[-d,0]$. By Corollary~\ref{derivedtensor}, 
    $M^{\otimes_B^{\LL}j}\cong M^{\otimes_Bj}$, for $j\geq1$, then we have the isomorphism $P^\bullet\otimes_BM_{j-2}\otimes_BP^\bullet\simeq M_j$ in $\Db{B^e}$. It's easy to see that each term of the total complex is projective as $B$-$B$-bimodules. And the total complex is supported in $[-2d,0]$. We get the first assertion.

    Let $Q_j^\bullet\rightarrow M_j$ be a $B$-$B$-bimodules projective resolution of length $\leq d_j$. Tensoring a projective $B$-$B$-bimodule on one side preserves projectivity on the other tensoring side, then by Corollary~\ref{derivedtensor} we have the isomorphism 
    $$
    A\otimes_B^{\LL}M^{\otimes_B^{\LL}j}\otimes_B^{\LL}A\cong A\otimes_BQ^\bullet_j\otimes_BA; \ 
    A\otimes_B^{\LL}M^{\otimes_B^{\LL}j}\otimes_B^{\LL}A\cong A\otimes_B M_j\otimes_BA
    $$
    in $\Db{A^e}$. The functor $A\otimes_B-\otimes_BA$ takes the projective $B$-$B$-bimodules to the projective $A$-$A$-bimodules. This gives the second assertion.
    It follows from \cite[Proposition 2.3]{CLMS21}, there exists a long exact sequence
   $$
   0\rightarrow A\otimes_BM_{p-1}\otimes_BA\rightarrow \cdots \rightarrow A\otimes_BM\otimes_BA \rightarrow A\otimes_B A\rightarrow A \rightarrow 0.
   $$
   Then  $\pd_{A^e}K\leq\max_{1\leq j<p}\{\pd_{A^e}C_j+j-1\} \leq \tau-1$.
\end{proof}

\begin{Lem}\label{tau-eventually}
Let $0\neq U^\bullet,V^\bullet\in \Db{B}$ and $0\neq X^\bullet,Y^\bullet\in \Db{A}$. The comparison maps
\begin{align}
    \Ext_A^i(FU^\bullet, GV^\bullet)\rightarrow \Ext_B^i(U^\bullet, V^\bullet)\label{Ext-U-V}\\
    \Ext_A^j(X^\bullet, Y^\bullet)\rightarrow \Ext_B^j(RX^\bullet, RY^\bullet)\label{Ext-X-Y}
\end{align}
are surjective at $i=d+s_U+t_V$ and $j=\tau+s_X+t_Y$, respectively, and are isomorphisms above the corresponding degrees. In particular,
the restrict functor $R$ is $\tau$-eventually homological isomorphism. Both $F$ and $G$ detect zero objects. 
\end{Lem}
 
\begin{proof}
Choose a projective $B\text{-}B$-bimodule resolution $P^\bullet$  of $M$ in $[-d,0]$ and a projective $A\text{-}A$-module resolution $Q^\bullet$ of $K[1]$ in $[-\tau, -1].$
Applying the functor $-\otimes_B^{\LL} U^\bullet$ (resp. $-\otimes_A^{\LL} X^\bullet$) to the triangle which induced by the short exact sequence $0\rightarrow B\rightarrow A\rightarrow M\rightarrow 0$ (resp. $0\rightarrow K\rightarrow A\otimes_B A\rightarrow A\rightarrow 0$ ). There are two distinguished triangles
    \begin{align}
    U^\bullet\rightarrow RFU^\bullet\rightarrow P^\bullet\otimes_BU^\bullet \rightarrow U^\bullet [1],\label{complex-tri-1}\\
    FRX^\bullet \rightarrow X^\bullet \rightarrow Q^\bullet\otimes_AX^\bullet \rightarrow FRX^\bullet [1],\label{complex-tri-2}
    \end{align}
   Clearly, each term of $P^\bullet\otimes_BU^\bullet$ (resp. $Q^\bullet\otimes_AX^\bullet$) is projective $B$-module (resp. $A$-module) and its cohomology vanish below $-d-s_{\scriptscriptstyle U}$ (resp. $-\tau-s_{\scriptscriptstyle X}$). Applying the functor $\RR\Hom_B(-, V^\bullet)$ (resp. $\RR\Hom_A(-, Y^\bullet)$). Computing maps in the homotopy category, We have $\Ext^i_B(P^\bullet\otimes_BU^\bullet, V^\bullet)=0$ for $i>d+s_U+t_V$ and $\Ext_A^j(Q^\bullet\otimes_AX^\bullet, Y^\bullet)=0$ for $j>\tau+s_X+t_Y$. Thus by the long exact sequences and $F\dashv R$ and $R\dashv G$, the composition map
    \begin{equation*}
        \Ext_A^i(FU^\bullet, GV^\bullet)\simeq \Ext_B^i(RFU^\bullet, V^\bullet)\rightarrow \Ext_B^i(U^\bullet, V^\bullet)
    \end{equation*}
    is surjective for $i=d+s_{\scriptscriptstyle U}+t_{\scriptscriptstyle V}$ and an isomorphism for $i>d+s_{\scriptscriptstyle U}+t_{\scriptscriptstyle V}$. And the map
    \begin{equation*}
    \Ext_A^j(X^\bullet, Y^\bullet)\rightarrow\Ext_A^j(FRX^\bullet, Y^\bullet)\simeq \Ext_B^j(RX^\bullet, RY^\bullet)
    \end{equation*}
    is surjective for $j=\tau+s_{\scriptscriptstyle X}+t_{\scriptscriptstyle Y}$ and an isomorphism for $j>\tau+s_{\scriptscriptstyle X}+t_{\scriptscriptstyle Y}$.

    Finally, if $FU^\bullet=0$, then $M\otimes_B^{\LL}U^\bullet\cong U^\bullet[1]$. Iterating and using Corollary~\ref{derivedtensor} yields $U^\bullet[p]\cong M_p\otimes_B^{\LL}U^\bullet=0$. The same argument applies to the opposite extension. Since $D(GV)\cong (DV)\otimes_B^{\LL}A$, as one sees by dualizing an injective resolution of $V$, it follows that $GV^\bullet=0$ implies $V^\bullet=0$.
\end{proof}

We now establish comparisons of Auslander bounds for individual complexes.
\begin{Prop}\label{Auslander-bound-complex}
    For $U^\bullet \in \Db{B}$ and $X^\bullet\in \Db A$, one has
    \begin{align}
    \rmB_A(X^\bullet)&\leq \max\{\tau+s_X,\rmB_B(RX^\bullet)\}\label{eq: com-ineq3},\\
      \rmB_B(RX^\bullet)&\leq\ell+\rmB_A(X^\bullet)\label{eq: com-ineq1},\\
      \rmB_A(FU^\bullet)&\leq\rmB_B(U^\bullet)\leq\max\{d-1+s_U,\ell+\rmB_A(FU^\bullet)\},\label{eq: com-ineq2}.
    \end{align}
     Moreover, if $R$ is essentially surjective, then $\rmB_B(RX^\bullet)\leq\max\{\tau+s_X, \rmB_A(X^\bullet)\}$ and $\rmB_A(FU^\bullet)=\rmB_B(U^\bullet)$.
\end{Prop}

\begin{proof}
   By Theorem~\ref{B-b-modules} it suffices to test the bounds on nonzero module $V\in \modcat B$ and $Y\in \modcat A$. 
   Lemma~\ref{tau-eventually} yields isomorphism $\Ext_A^i(X^\bullet, Y)\cong\Ext_B^i(RX^\bullet, RY), i\geq\tau+s_X.$
   It follows that
   $$\max\{\tau+s_X,\rmP_A(X^\bullet, Y)\}= \max\{\tau+s_X, \rmP_B(RX^\bullet, RY)\}.$$
   Thus $\rmP_A(X^\bullet, Y)<+\infty$ if and only if $\rmP_B(RX^\bullet, RY)<+\infty$.
   Taking the supremum over such $Y$ gives (\ref{eq: com-ineq3}). If $R$ is essentially surjective, then every nonzero $B$-module is isomorphic to some $RY$. Hence taking the supremum over such $Y$ gives $\rmB_B(RX^\bullet)\leq\max\{\tau+s_X, \rmB_A(X^\bullet)\}$.
   
    By Lemma~\ref{tau-eventually}, $GV\neq 0$, then the adjunction $R\dashv G$ yields $\rmP_B(RX^\bullet, V)=\rm P_A(X^\bullet, GV)+t_{GV},$
    Moreover, since $\rmH^i(GV)=\Ext^i_B(A,V)$, we have $0\leq t_{GV}\leq \ell$. Taking the supremum over such $V$ gives (\ref{eq: com-ineq1}). Similarly, the adjunction $F\dashv R$ yields $\rmP_A(FU^\bullet, Y)=\rmP_B(U^\bullet, RY).$
    Taking the supremum over such $Y$ gives the first inequality of (\ref{eq: com-ineq2}).
    Furthermore, if $R$ is essentially surjective, then every $B$-module is isomorphic to $RY$ for some $A$-module $Y$. Consequently, $\rmB_A(FU^\bullet)=\rmB_B(U^\bullet)$. 
   
  Finally, for the second inequality of~(\ref{eq: com-ineq2}), suppose $\rmP_B(U^\bullet, V)=\alpha<+\infty$, then by Lemma~\ref{tau-eventually}, $P_A(FU^\bullet, GV)<+\infty$. If $\alpha\leq d-1+s_U$, the desired bound holds trivially. Suppose $\alpha>d-1+s_U$, the map~(\ref{Ext-U-V}) in Lemma~\ref{tau-eventually} is surjective for $\alpha$ and isomorphism for $i>\alpha$. Thus $\rmP_B(U^\bullet,V)=\alpha$ implies
   $\Ext_A^\alpha(FU^\bullet,GV)\neq 0,\ \ \Ext_A^i(FU^\bullet, GV)= 0,\ i>\alpha,$
   In particular, $GV\neq 0$ and $\alpha=\rmP_A(FU^\bullet, GV)+t_{GV}\leq \rmB_A(FU^\bullet)+\ell$.
   Therefore,
   $\rmP_B(U^\bullet, V) \leq \max\{d-1+s_U, \rmB_A(FU^\bullet)+\ell\}.$
   Taking the supremum completes the proof. 
\end{proof}

Proposition~\ref{Auslander-bound-complex} establishes a comparison between the Auslander bounds of complexes under bounded extensions. For $\fab$, we also need to establish explicit estimates for the Auslander bounds of modules. For $U\in \modcat B$, set $Z_U=A\otimes_B\Omega_B^rU$.

\begin{Lem}\label{FU-Z_U}
    Let $U\in\modcat B$. Then $F(\Omega_B^rU)\cong Z_U$ and there is a triangle 
\begin{equation}\label{eq: FU-Z_U-tri}
    P_U^\bullet\longrightarrow FU\longrightarrow Z_U[r]\longrightarrow P_U^\bullet[1],
\end{equation}
 in $\Db A$, where $P_U^\bullet$ is a complex of projective $A$-module concentrated in $[-r+1,0]$, with $P_U=0$ if $r=0$. For $Y\in \modcat A$ and $i>r$ one has 
\begin{align}
\Ext_A^{\,i-r}(Z_U,Y)\cong\Ext_A^i(FU,Y)\cong \Ext_B^i(U,RY).\label{eq:onesource}
\end{align}
\end{Lem}

\begin{proof}
    Since $r=\pd_{B^{op}}A$, dimension shifting gives  $\Tor_i^B(A,\Omega_B^rU)\cong\Tor_{i+r}^B(A,U)=0$ for $i>0$. By Lemma~\ref{derived-ordinary-tensor}, we have $F(\Omega_B^rU)=A\otimes_B^{\LL}\Omega_B^rU\cong A\otimes_B\Omega_B^rU$.

    Let $Q_U^\bullet\rightarrow U$ be a minimal projective resolution. For $j>0$, the complex
     $$Q_j^\bullet= (0 \rightarrow \Omega_B^jU\rightarrow Q_U^{1-j}\rightarrow\cdots\rightarrow Q_U^0\rightarrow0)$$ is quasi-isomorphic to $U$. The brutal truncation $\sigma_{\geq1-j}Q_j^\bullet=\sigma_{\geq1-j}Q_U^\bullet$ is a subcomplex of $Q_j^\bullet$ has quotient $\Omega_B^jU[j]$.
    Apply the functor $F=A\otimes_B^{\LL}-$ to the resulting triangle gives
    $$F(\sigma_{\geq1-j}Q_U^\bullet)\rightarrow FU\rightarrow F(\Omega_B^jU)[j]\rightarrow F(\sigma_{\geq1-j}Q_j^\bullet)[1].$$
   Let $j=r$, then $F(\Omega_B^rU)\cong Z_U$ gives \eqref{eq: FU-Z_U-tri} with $P_U^\bullet=A\otimes_B\sigma_{\geq1-r}Q_U^\bullet$. For every $Y\in\modcat A$ and $i>r$, applying the functor $\RR\Hom_A(-,Y)$ to the triangle \eqref{eq: FU-Z_U-tri}. Since $\Ext_A^i(P_U^\bullet,Y)=0$ for $i\geq r$, the long exact sequence induces $\Ext_A^{i-r}(Z_U,Y)\cong\Ext_A^i(FU,Y)$ for $i>r$. Then the adjunction $F\dashv R$ completes the proof.    
\end{proof}

\begin{Remark}
    For $V\in\modcat B$, set $W_V=\Hom_B(A,\Omega_B^{-\ell}V)$. Since $R$ is an exact functor, its right adjoint $\Hom_B(A,-)$ preserves injective modules. Thus by a dual argument and derived adjunction $R\dashv G$, we have $\Ext_B^i(RX,V)\simeq\Ext_A^{\,i-\ell}(X,W_V)$, for $i>\ell$. Combine this isomorphism and Lemma~\ref{FU-Z_U}, using Lemma~\ref{tau-eventually}, we have $\Ext_B^i(U,V)\cong \Ext_A^{i-h}(Z_U,W_V)$ for $i>\max\{d,h\}$.
\end{Remark}

We now establish comparisons of Auslander bounds for individual modules.
\begin{Prop}\label{Auslander-bounds-modules}
    For $U\in \modcat B$ and $X\in \modcat A$, 
\begin{flalign}
\rmb_A(X)&\leq \max\{\tau,\rmb_B(RX)\}\label{eq:inequ1}\\
 \rmb_B(RX)&\leq \ell+\rmb_A(X)\label{eq:inequ2}\\
 \rmb_B(U)&\leq\max\{d-1,h+\rmb_A(Z_U)\}\label{eq:inequ3}\\
 \rmb_A(Z_U)&\leq\max\{0,\rmb_B(U)-r\}\label{eq:inequ4}
\end{flalign}
Moreover, if $R:\modcat A\rightarrow \modcat B$ is essentially surjective, then 
$$\rmb_B(RX)\leq \max\{\tau,\rmb_A(X)\},\ \ \max\{0,\rmb_A(Z_U)\}=\max\{0,\rmb_B(U)-r\}.$$
In this case equality holds in~\eqref{eq:inequ4} if and only if $\pd_BU\geq r$. In particular, if $\rmb_B(U)\geq r$, then $\rmb_B(U)=r+\rmb_A(Z_U)$.
\end{Prop}

\begin{proof}
    The case $X=0$ and $U=0$ follow from our conventions for the corresponding inequalities. Thus we may assume that both $X$ and $U$ are nonzero. Since $s_X=s_U=0$, inequalities~(\ref{eq:inequ1}) and~(\ref{eq:inequ2}) follows from Proposition~\ref{Auslander-bound-complex} and Theorem~\ref{B-b-modules}.  If $R$ is essentially surjective, Proposition~\ref{Auslander-bound-complex} also gives $\rmb_B(RX)\leq \max\{\tau,\rmb_A(X)\}$.

    For inequality~(\ref{eq:inequ3}) and ~(\ref{eq:inequ4}), by Lemma~\ref{tau-eventually}, $FU\neq 0$. Since $H^{-i}(FU)\cong \Tor^B_i(A,U)=0$ for $i>r$, we have $s_{FU}\leq r$. Let $Q_U^\bullet\rightarrow U$ be a minimal projective resolution,  then $A\otimes_BQ^\bullet$ is a bounded above projective resolution of $FU^\bullet$. By right exactness, we have $C^{-r}(A\otimes_BQ^\bullet)\cong Z_U$. Theorem~\ref{B-b-modules} and   Proposition~\ref{Auslander-bound-complex} give, respectively, 
    \begin{equation}\label{equality-BFU-bZ_U}
        \max\{r,\rmB_A(FU)\}=r+\max\{0,\rmb_A(Z_U)\}
    \end{equation}
    \begin{equation}\label{eq:BFU-bU}
        \rmB_A(FU)\leq \rmb_B(U)\leq \max\{d-1, \ell+\rmB_A(FU)\}.
    \end{equation}
    If $Z_U\neq 0$, then by Remark~\ref{basic-facts} $\rmb_A(Z_U)\geq 0$ and hence $\rmB_A(FU)\leq r+\rmb_A(Z_U)$. It follows from \eqref{equality-BFU-bZ_U} that
    $\rmb_B(U)\leq\max\{d-1,\ell+\rmB_A(FU)\}\leq\max\{d-1,h+\rmb_A(Z_U)\}.$
    which proves (\ref{eq:inequ3}).
    Since $F$ detects zero objects by Lemma~\ref{tau-eventually} and $F(\Omega_B^rU)\cong Z_U$ by Lemma~\ref{FU-Z_U}, the minimality of the projective resolution gives 
    $$Z_U=0\Leftrightarrow \Omega_B^rU=0\Leftrightarrow\pd_BU<r.$$ 
     If $Z_U=0$. By the exact short sequence $0\rightarrow B\rightarrow A\rightarrow M\rightarrow 0$, then $r=\pd_{B^{op}}A\leq\pd_{B^e}M=d$. Thus $\rmb_B(U)\leq \pd_B(U)\leq r-1\leq d-1$. 
     This proves (\ref{eq:inequ3}) in both cases. Furthermore, \eqref{equality-BFU-bZ_U} and \eqref{eq:BFU-bU} also yield
    $\rmb_A(Z_U)\leq \max\{0,\rmB_A(FU)-r\}\leq \max\{0,\rmb_B(U)-r\},$
    which proves (\ref{eq:inequ4}).
   
    Finally, if $R$ is essentially surjective, By Theorem~\ref{B-b-modules} and Proposition~\ref{Auslander-bound-complex}, we have $\rmB_A(FU)=\rmB_B(U)=\rmb_B(U)$. Consequently, $\max\{0,\rmb_A(Z_U)\}=\max\{0,\rmb_B(U)-r\}$. Since $\rmb_A(0)=-\infty$, equality in (\ref{eq:inequ4}) holds precisely when $Z_U\neq0$, equivalently when $\pd_BU\geq r$. If $\rmb_B(U)\geq r$, then $\pd_B(U)\geq\rmb_B(U)\geq r$, so equality in (\ref{eq:inequ4}) yields $\rmb_B(U)=r+\rmb_A(Z_U)$.  
\end{proof}

\begin{Thm}\label{mainthm}
 For a bounded extension $B\subset A$,
 \begin{flalign}
     \gb(A)&\leq \max \{\tau, \gb(B)\},\ \ \ \  \gb(B)\leq\max\{d-1, h+\gb(A)\};\label{gb-estimate}\\
  \fab(A)&\leq \max \{\tau, \fab(B)\},\ \ \fab(B)\leq\max\{d-1, h+\fab(A)\}.\label{fab-eastimate}
 \end{flalign}
  In particular, finiteness of each invariant is equivalent on the two sides. \\
  Moreover, if $B\subset A$ admits an algebra retraction, then 
  $$\gb(B)\leq\gb(A)\leq\max\{\tau,\gb(B)\}; \ \ \fab(B)\leq\fab(A)\leq\max\{\tau,\fab(B)\}. $$
\end{Thm}

\begin{proof}
   By Proposition~\ref{Auslander-bounds-modules}, taking supremum in (\ref{eq:inequ1}) and (\ref{eq:inequ3}) gives (\ref{gb-estimate}). When $\rmb_A(X)<+\infty$, the inequality~(\ref{eq:inequ2}) ensures $\rmb_B(RX)<+\infty$. Hence (\ref{eq:inequ1}) gives the first finitistic estimate. When $\rmb_B(U)<+\infty$, the inequality~(\ref{eq:inequ4}) ensures $\rmb_A(Z_U)<+\infty$. The inequality (\ref{eq:inequ3}) gives the second finitistic estimate.
    
    Suppose the inclusion has a retraction $\pi: A\rightarrow B$. Then $\pi$ induces a exact functor $S:\modcat B\rightarrow \modcat A$ with $RS=Id_{\modcat B}$. In every degree the composition
    $$\Ext_B^i(U,V)\hookrightarrow \Ext_A^i(SU,SV)\rightarrow\Ext_B^i(U,V)$$
   is the identity by \cite[Corollary 2.5]{DK08}. And for $i>\tau$ the second map is an isomorphism by Lemma~\ref{tau-eventually}. Hence $\rmp_B(U,V)\leq\rmp_A(SU,SV)$ and $\rmp_B(U,V)<+\infty\Leftrightarrow \rmp_A(SU,SV)<+\infty$. Taking the supremum over all such $V$ and using (\ref{eq:inequ1}) in Proposition~\ref{Auslander-bounds-modules} gives $\rmb_B(U)\leq \rmb_A(SU)\leq\max\{\tau, \rmb_B(U)\}$. In particular, $\rmb_B(U)<+\infty\Leftrightarrow \rmb_A(SU)<+\infty$. Taking the supremum over all such $U$ completes the proof.
\end{proof}

\begin{Remark}
    If $R$ is essentially surjective, Proposition~\ref{Auslander-bounds-modules} also yields the reverse threshold with $\tau$, analogous to that established for cleft extension in \cite[Proposition 4.2]{WW26}.
\end{Remark}

\begin{Cor}
    Let $B\subset A$ be a bounded extension. Then $A$ satisfies $(\mathrm{AC})$ if and only if $B$ does. The same holds for $(\mathrm{UAC})$.
\end{Cor}

 We compose paths from right to left, (precisely, denote $\bullet\xrightarrow{a}\bullet\xrightarrow{b}\bullet$ by $ba$) and denote $J$ the arrow ideal of the quiver. Write $D=\bfk [\epsilon]/(\epsilon^2)$ and by \cite[Example 3.6]{WW26}, $\gb(D)=\fab(D)=0$ and $\gldim(D)=\infty$. 
\begin{Exam}\label{tau-necessary}
    Let $A_0=\bfk Q$, where $Q$ is the quiver $1\xrightarrow{\alpha}2$, and $B_0=\bfk e_1\oplus \bfk e_2$, where $e_i, i=1,2$ are trivial paths.  Consider the algebra extension $B=B_0\times D\subset A=A_0\times D$. Killing $\alpha$ gives a retraction. The quotient $M=\bfk\alpha$ is projective over $B^e$ since it is supported on $B_o^e\cong\bfk^4$. As $\alpha=e_2\alpha e_1$, we have $M\otimes_BM=0$. Therefore, $B\subset A$ is a split bounded extension with $p=2,r=\ell=d=0,\tau=1$. 
    Therefore, it follows from $\gldim(A_0)=1, \gldim(B_0)=0$ that $\gb(A)=\gb(A_0)=1, \gb(B)=\gb(B_0)=0$. 

    Thus $\tau$ in Theorem~\ref{mainthm} cannot in general be omitted even if split bounded extension.
\end{Exam}

\begin{Exam}\label{h-necessary}
    Let $B=\bfk Q/J^2$, where $Q$ is the following quiver
     $$\begin{tikzcd}
	1 \arrow{r}{a} \arrow[bend left=30]{rrr}{u}
    & 2 \arrow{r}{b}
    & 3 \arrow{r}{c}
    & 4
\end{tikzcd}$$

Let $A=\bfk Q'/ <sa-e_1, ba, cb>$, where $Q'=Q\cup\{s\}$.
    $$\begin{tikzcd}
	1 \arrow{r}{a} \arrow[bend left=30]{rrr}{u}
    & 2 \arrow[bend left=50]{l}{s}
        \arrow{r}{b}
    & 3 \arrow{r}{c}
    & 4
\end{tikzcd}$$
Let $T_2$ stand for the simple right $B$-module corresponding to the vertex 2. Then $M=A/B\cong Be_1\otimes_{\bfk}T_2.$ As $T_2e_1=0$, we have $M\otimes_BM=Be_1\otimes_{\bfk}T_2e_1\otimes_{\bfk}T_2=0.$ The module ${}_BM$ is projective, so $\Tor_i^B(M,M)=0, i>0$.
A minimal projective resolution of $T_2$ as right $B$-module is 
$$0\rightarrow e_1B \rightarrow e_2B \rightarrow T_2 \rightarrow 0.$$
Hence $p=2, d=1, \ell=0$ and $r\leq 1$. It follows that $B\subset A$ is a bounded extension. But since $sa=e_1$, there is no algebra retraction.
By \cite[Remark 2.1]{LMM17}, $\gldim(B)=3$. Hence, $\fab(B)=\gb(B)=3$. 

Let $p=as, q=e_2-as$, then $e_2=p+q$. Since $sa=e_1$, we have $Ae_1\cong Ap$. It follows that $A$ is not a basic algebra. Let $e=e_1+q+e_3+e_4$, then $p=as=ae_1s\in AeA$. Thus $1_A=e+p\in AeA$, $AeA=A$, we have $\modcat A\simeq \modcat {eAe}$. Moreover, $qA\cong T_2$ as right $B$-module and $T_2$ is not projective, thus
we have $r=\pd_{B^{op}}A=1$. By a simple computation, we have $eAe\cong \bfk Q''/J^2$, where $Q''$ is the quiver
 $$\begin{tikzcd}
	1 \arrow[bend left=30]{rrr}{u}
    & 2' \arrow{r}{b}
    & 3 \arrow{r}{c}
    & 4
\end{tikzcd}$$
By \cite[Remark 2.1]{LMM17}, $\gldim(A)=\gldim(\bfk Q''/J^2)=2$. Hence, $\fab(A)=\gb(A)=2$.
Moreover, we can consider $A'=A\times D, B'=B\times D$. 

This example shows that neither $\gb(B)\leq \gb(A)$ nor $\fab(B)\leq \fab(A)$ holds in general for nonsplit bounded extension.
\end{Exam}

\section{Triangular matrix algebras and arrow removal}\label{Applications}

   Let $\Lambda, \Gamma$ be finite dimensional $\bfk$-algebras and $M$ a $\Gamma\text{-}\Lambda$-bimodule. Put  
   $$A=\left(\begin{matrix}
   \Lambda & 0\\ 
{_{\Gamma}M_{\Lambda}} & \Gamma   
\end{matrix}\right),\ \  B=\Lambda\times\Gamma$$
Then $A\cong B\ltimes M,  M\mathop{\otimes}_BM=0, \ \mathrm{and}\
 \Tor _i^B(M, M)=0,\  \mathrm{for}\ i\geq 1.$
 By \cite[Proposition 5.4]{QXZZ24}, the extension $B\subset A$ is a bounded extension if and only if $\pd_{\Gamma\otimes \Lambda^{op}}M<\infty$.
In this case, $p=2$.
\begin{Prop}\label{tri-application}
    Keep the above notations. Assume that $d=\pd_{\Gamma\otimes \Lambda^{op}}M<\infty$, then 
  $$gb(B)\leq gb(A)\leq \max\{d+1,gb(B)\}; \ \ \fab(B)\leq\fab(A)\leq\max\{d+1,\fab(B)\}.$$
\end{Prop}

\begin{proof}
    Use Remark~\ref{basic-facts}(iii) and the split case of Theorem~\ref{mainthm}, with $\tau=d+1$.
\end{proof}

\begin{Exam}\label{tri-example}
    Let $D=\bfk [\epsilon]/(\epsilon^2)$ and set $A=\left(\begin{smallmatrix}
   \bfk & 0\\
D & D  
\end{smallmatrix}\right), B=\bfk\times D$.
The module $M=D$ is a projective $B$-$B$-bimodule and therefore $B\subset A$ be a bounded extension. In particular, $d=0$.
By Remark~\ref{basic-facts},  
$\gb(B)=\fab(B)=0,\ \text{and} \  \gldim(B)=\infty.$ 
By Proposition~\ref{tri-application} and \cite[Proposition 5.6]{QXZZ24} , we have
$\gb(A)\leq 1 , \fab(A)\leq 1, \ \text{and} \ \gldim(A)=\infty.$ 
We now show that both upper bounds are attained. It is well known \cite{Green82} a left $A$-module can be represented as triples $(X, Y, f)$ with $f:M\otimes_\Lambda X\rightarrow Y$. By \cite[Section III, Proposition 2.5]{ARS97}, the modules $P_1=(k, D, id_D)$ and $P_2=(0, D, 0)$ are indecomposable projective $A$-modules and $T=(\bfk, 0, 0)$ is a simple $A$-module. There is an exact sequence 
$$0\rightarrow P_2\rightarrow P_1 \rightarrow T \rightarrow 0.$$
Applying the functor $\Hom_A(-, P_2)$, therefore gives
$$\Ext_A^1(T,P_2)=\Hom_A(P_2,P_2)\cong D \neq0.$$
It follows that $\rmb_A(T)=\pd_A T=1$. Consequently, $\gb(A)=\fab(A)=1$.
\end{Exam}

\begin{Remark}
    The constant $d+1$ cannot in general be omitted or replaced by smaller integer even $M$ is projective as a bimodule. 
\end{Remark}

   Let $A$ be an admissible quotient $\bfk Q/I$ of a path algebra $\bfk Q$ over a field $\bfk$.
Consider an arrow $\alpha$ in $Q$ such that $\alpha$ does not occur in a minimal generating set
of $I$. The {\it arrow removal algebra} $B =A/\langle \overline{\alpha} \rangle$ of $A$
was investigated in \cite{CLMS20, DK08, EPS22, GPS21}. 
Indeed, it follows from \cite[Theorem A]{GPS21} that $A=B\ltimes M$ where
$M$ is projective as a $B$-$B$-bimodule and $M\otimes _BM=0$.
Therefore, $B\subset A$ is a bounded split extension. And by \cite[Corollary 3.3]{EPS22}, the functor $R:\modcat A\rightarrow \modcat B$ is a $1$-eventually homological isomorphism.
\begin{Prop}\label{arrow-removal}
    For an  arrow removal $A\rightarrow B$ as above,
    $$gb(B)\leq gb(A)\leq \max\{1,gb(B)\}; \ \ \fab(B)\leq\fab(A)\leq\max\{1,\fab(B)\}.$$
\end{Prop}

\begin{Remark}
    Denote $\beta=\gb,\fab$. In the case of a single arrow, Proposition~\ref{arrow-removal} improves the inequality $\beta(B)\leq\max\{1,\beta(A)\}$ in \cite[Theorem 4.3]{WW26} to $\beta(B)\leq\beta(A)$, while retaining the same upper bound for $\beta(A)$. This upper bound is sharp, as illustrated by Example~\ref{tri-example}. Indeed, the quiver $A$ consists of an arrow $a:1\rightarrow 2$ with a loop $b$ at vertex 2, with $b^2=0$ as the only defining relation. Removing $a$ yields $B$, and we have $\beta(A)=1>\beta(B)=0$. Compare \cite[Example 4.5]{WW26}.
\end{Remark}

\section{Homological conjectures under bounded extension}\label{homological-conjectures}
 In this section, we study the Auslander-Reiten conditions and Gorenstein symmetry for the two algebras in a bounded extension. Throughout this section we keep the notation of Section~\ref{Auslander-bounds-for-bounded-extensions}.
 
\textbf{Auslander-Reiten Conjecture}: Let $R$ be a ring. If $E\in \modcat R$ and $\Ext_R^i(E,E\oplus R)=0$ for all $i>0$, then $E$ is projective.

\textbf{Generalized Auslander-Reiten Conjecture}: Let $R$ be a ring. If $E\in \modcat R$ and $\Ext_R^i(E,E\oplus R)=0$ for all $i>>0$, then $\pd_RE<+\infty$.

\textbf{Gorenstein symmetry Conjecture}: Let $R$ be an artin algebra. Then $\id_RR<+\infty$ if and only if $\id_{R^{op}}R<+\infty$.

For a finite dimensional algebra $\Lambda$ and $n\in \mathbb N_0$, set $\mathcal E_n(\Lambda)=\{U\in\modcat \Lambda\ | \ \Ext_\Lambda^i(U,U\oplus\Lambda)=0 \ \text{for all} \ i>n\}$.

Write $(\mathrm{AR_n})$ the assertion that $\pd_\Lambda U\leq n$ for every $U\in \mathcal E_n(\Lambda)$. The case $n=0$ is the classical Auslander-Reiten condition.  Requiring $(\mathrm{AR_n})$ for all $n$ gives the generalized condition.

\begin{Lem}\cite[Theorem 2.11]{Wei11}\label{AR-condition}
    Let $U\in\modcat \Lambda$. If $U\in \mathcal E_n(\Lambda)$, then $\rmb_\Lambda(U)=\pd_\Lambda(U)$. Moreover, if this value is finite, then it is at most $n$.
\end{Lem}

\begin{proof}
    For $U=0$ the assertion follows from the conventions.
    If $0<\pd_\Lambda U =m<+\infty$, then the short exact sequence $0\rightarrow P^m\rightarrow P^{1-m}\rightarrow \Omega_\Lambda^{m-1}U\rightarrow 0$ in a minimal projective resolution $P^\bullet$ of $M$ is nonsplit. Hence $\Ext_\Lambda^m(U,\Lambda)\neq 0$, $m\leq n$. By Remark~\ref{basic-facts}, $\rmb_\Lambda(U)=\pd_\Lambda(U)\leq n$. If $\pd_\Lambda(U)=+\infty$, then for each $j\geq 1$, the short exact sequences $0\rightarrow \Omega_\Lambda^{j}M\rightarrow P^{1-j}\rightarrow \Omega_\Lambda^{j-1}M\rightarrow 0$ is nonsplit. It follows that $\Ext_\Lambda^j(U,\Omega_\Lambda^jU)\neq 0$. Since $\Ext_\Lambda^i(U,\Lambda)=0$ for $i>n$, shifting in the second variable gives $\Ext_\Lambda^i(U,\Omega_\Lambda^jU)\cong\Ext_\Lambda^{i-j}(U,U)=0$ for $i>j+n$. Thus $j\leq p_\Lambda(U,\Omega_\Lambda^jU)\leq j+n$ for every $j\geq 1$, so $\rmb_\Lambda(U)=+\infty$.
\end{proof}

\begin{Lem}\label{fin-proj-dim-Ext}
    Let $U\in\modcat\Lambda$  and $n\geq0$ with $\rmp_\Lambda(U,\Lambda)\leq n$. Let $Q^\bullet$ be a bounded complex which each term has finite projective dimension and $Q^j=0, j>m$. Then $\Ext_\Lambda^i(U,Q^\bullet)=0$ for $i>n+m$. 
\end{Lem}

\begin{proof}
Since $\rmp_\Lambda(U,\Lambda)\leq n$, then $\Ext_\Lambda^{i}(U,\Lambda)=0$ for $i>n$. It follows that $\Ext_\Lambda^i(U,P)=0$, for $i>n$ and  every projective module $P$.
Let $V\in \modcat\Lambda$ with $\pd_\Lambda V=\alpha<\infty$. The short exact sequences $0\rightarrow \Omega_\Lambda^{j+1}V\rightarrow P^{-j}\rightarrow \Omega_\Lambda^jV\rightarrow 0$ and $\Omega_\Lambda^\alpha V=P^{-\alpha}$ give $\Ext_\Lambda^i(U,V)=0$ for $i>n$. Now filter $Q^\bullet$ by its brutal truncations. Each successive quotient is $Q^j[-j]$, and $\Ext_\Lambda^i(U,Q^j[-j])=\Ext_\Lambda^{i-j}(U,Q^j)=0$ for $i>n+m$. The long exact sequences complete the proof.
\end{proof}

\begin{Lem}\label{RX-B-Ext}
Let $X\in \modcat A$. Then 
\begin{flalign}
\rmp_A(X,A)&\leq\max\{\tau,\rmp_B(RX,B)\}\label{p-X}\\
\rmp_B(RX, B)&\leq \max\{\tau, \rmp_A(X,A)\}+p-1\label{p-RX}
\end{flalign}
\end{Lem}

\begin{proof}
    Since $R$ is a $\tau$-eventually homological isomorphism, $\Ext_A^i(X,A)\cong \Ext_B^i(RX,RA)$ for $i>\tau$. By Lemma~\ref{fin-proj-dim-Ext} and $\pd_BRA<+\infty$, we get the first inequality.
    
   For $0\leq j<p$, we have $\pd_A(A\otimes_BM_j)<+\infty$. Indeed, $A\otimes_BM_0\cong A$. For $1\leq j<p$ we have $\Tor_i^B(A,M_j)=0$ for $i>0$ and $\pd_{B^e}M_j<+\infty$ by Lemma~\ref{lem-ring-extension-tor} and Lemma~\ref{length}. Inducing a finite projective resolution of $M_j$ therefore proves the assertion. Suppose $\rmp_A(X,A)=n<+\infty$, for $i>\max\{\tau,n\}$, Lemma~\ref{tau-eventually} and Lemma~\ref{fin-proj-dim-Ext} give
  \begin{equation}\label{eq: tau-n-0}
      \Ext_B^i(RX,R(A\otimes_BM_j))\cong\Ext_A^i(X,A\otimes_BM_j)=0.
  \end{equation}
  Tensoring \eqref{eq:sesbasic} with $M_j$ gives exact sequences
  \begin{equation}\label{rep-tri}
      0\rightarrow M_j\rightarrow R(A\otimes_BM_j)\rightarrow M_{j+1}\rightarrow 0, \ \ 0\leq j<p.
  \end{equation}
  Applying the functor $\Hom_B(RX,-)$. Starting with $M_p=0$ and using \eqref{eq: tau-n-0}, descending induction gives $\Ext_B^i(RX,M_j)=0$ for $i>\max\{n,\tau\}+p-1-j$. In particular, $\Ext_B^i(RX,B)=0$ for $i>\max\{n,\tau\}+p-1$. 
\end{proof}

\begin{Lem}\label{syzygy-right-Ext}
    If $X\in \modcat A$ and $\rmp_A(X,A)\leq n$ for $n\geq0$. Then for every $i>n$ and $j>0$, 
    $$\Ext_A^i(X,FRX)\cong \Ext_A^{i+j}(X,F(\Omega_B^jRX)).$$
\end{Lem}

\begin{proof}
    Let $Q^\bullet\rightarrow RX$ be a minimal projective resolution over $B$. Applying the construction in the proof of Lemma~\ref{FU-Z_U}, taking brutal truncation and the $j$-th syzygy of $RX$, apply the functor $F=A\otimes_B^{\LL}-$, we have the triangle
    $$F(\sigma_{\geq1-j}Q^\bullet)\rightarrow FRX\rightarrow F\Omega_B^jRX[j]\rightarrow F(\sigma_{\geq1-j}Q^\bullet)[1].$$
    where $F(\sigma_{\geq1-j}Q^\bullet)$ is a complex of projective $A$-modules concentrated in $[1-j,0]$.  
    By Lemma~\ref{fin-proj-dim-Ext}, $\Ext_A^i(X,F(\sigma_{\geq1-j}Q^\bullet))=0$ for $i>n$. Hence 
    $$\Ext_A^i(X,FRX)\cong \Ext_A^{i+j}(X,F(\Omega_B^jRX)). \ \ i>n, j>0$$
\end{proof}
 
\begin{Thm}\label{AR-conjecture}
    Let $X\in \mathcal E_n(A)$ and $U\in \mathcal E_n(B)$. Then
    \begin{flalign}
        \pd_AX\leq n&\Leftrightarrow \rmb_B(RX)<+\infty,\label{eq: X-E} \\
        \pd_BU\leq n&\Leftrightarrow \rmB_A(FU)<+\infty\Leftrightarrow \rmb_A(Z_U)<+\infty.\label{eq: U-E}
    \end{flalign}
    Moreover, $Z_U\in \mathcal E_n(A)$ and $\Omega_B^{\tau+p}RX\in \mathcal E_n(B)$. In particular, 
    \begin{center}
         $A$ satisfies $(\mathrm{AR_n})$ $\Leftrightarrow$  $B$ satisfies $(\mathrm{AR_n})$. 
    \end{center}
\end{Thm}

\begin{proof}
For $T\in\mathcal E_n(\Lambda)$,  Remark~\ref{basic-facts} and Lemma~\ref{AR-condition} show that $\pd_\Lambda T\leq n$ if and only if $\rmb_\Lambda(T)<+\infty$.  Then the finiteness equivalences in Proposition~\ref{Auslander-bounds-modules} and Proposition~\ref{Auslander-bound-complex} gives (\ref{eq: X-E}) and $(\ref{eq: U-E})$.

By Lemma~\ref{tau-eventually}, the cone of $U\rightarrow RFU$ is represented by projective modules in $[-d,0]$. Thus it follows from Lemma~\ref{fin-proj-dim-Ext} and $U\in\mathcal E_n(B)$ that $\Ext_B^i(U,RFU)\cong \Ext_B^i(U,U)=0$ for $i>n$. Applying the functor $R$ to the triangle in Lemma~\ref{FU-Z_U} gives
$$RP_U^\bullet\longrightarrow RFU\longrightarrow RZ_U[r]\longrightarrow RP_U^\bullet[1].$$
 The complex $RP_U^\bullet$ is concentrated in nonpositive degrees. Each term lies in $\operatorname{add}_B(RA)$ and thus has projective dimension at most $\ell=\pd_B RA$. Therefore, Lemma~\ref{fin-proj-dim-Ext} gives $\Ext_B^i(U,RP_U^\bullet)=0$ for $i>n$.
The resulting long exact sequence and  Lemma~\ref{FU-Z_U} yield
$$\Ext_A^i(Z_U,Z_U)\cong \Ext_B^{i+r}(U,RZ_U)\cong \Ext_B^i(U,RFU)=0,$$
$$\Ext_A^i(Z_U,A)\cong\Ext_B^{i+r}(U,RA)=0.$$

 Set $Y=\Omega_B^{\tau+p}RX$ and $i>n$. Since $X\in\mathcal E_n(A)$, the dimension shifting and Lemma~\ref{RX-B-Ext} gives
  $$\Ext_B^i(Y, B)\cong \Ext_B^{i+\tau+p}(RX,B)=0.$$
  For the self-extensions we claim
  \begin{align*}
      \Ext_B^i(Y,Y)&\cong\Ext_B^{i+\tau+p}(RX,Y)\cong \Ext_B^{i+\tau+p}(RX,RFY)\\
      &\cong\Ext_A^{i+\tau+p}(X,FY)\cong\Ext_A^i(X,FRX)\cong\Ext_A^i(X,X).
  \end{align*}
  The first isomorphism is given by dimension shifting. For the second, the cone $Y\rightarrow RFY$ is a bounded complex of projectives in nonpositive degrees by Lemma~\ref{tau-eventually}. By $X\in\mathcal E_n(A)$ and Lemma~\ref{RX-B-Ext}, we have $\rmp_B(RX,B)<+\infty$. Thus the isomorphism follows from $\pd_{B^e}M<+\infty$ and Lemma~\ref{fin-proj-dim-Ext}. The third follows from \eqref{Ext-X-Y} and $FY\neq0$ has no positive cohomology. The fourth follows from Lemma~\ref{syzygy-right-Ext}. Finally, consider the triangle (\ref{complex-tri-2}), $Q^\bullet\otimes_A X$ is a complex of projectives in $[-\tau,-1]$. The last isomorphism follows from Lemma~\ref{fin-proj-dim-Ext}. Hence $\Ext_B^i(Y,Y)=0$.

  Suppose first $A$ satisfies $(\mathrm{AR_n})$. For any $U\in\mathcal E_n(B)$, we have shown that $Z_U\in \mathcal E_n(A)$. Hence by Remark~\ref{basic-facts}, $\rmb_A(Z_U)=\pd_AZ_U\leq n<+\infty$. It follows from (\ref{eq: U-E}) that $\pd_BU\leq n$. Thus $B$ satisfies $(\mathrm{AR_n})$. Conversely, suppose $B$ satisfies $(\mathrm{AR_n})$. For any $X\in\mathcal E_n(A)$, we have $Y=\Omega_B^{\tau+p}RX\in\mathcal E_n(B)$, whence $\pd_BY\leq n$. By dimension shifting and Remark~\ref{basic-facts}, we have $\rmb_B(RX)=\pd_BRX\leq n+\tau+p<+\infty$. Consequently, (\ref{eq: X-E}) yields $\pd_AX\leq n$, proving that $A$ satisfies $(\mathrm{AR_n})$.
\end{proof}

\begin{Thm}\label{GS-conjecture}
    The Gorenstein symmetry conjecture holds for $A$ if and only if it holds for $B$. More precisely, 
    \begin{align}
        \id_AA&\leq\max\{\tau, \id_BB\}, \ \ \id_BB\leq r+p-1+\id_AA,\label{left-inj-dim}\\
        \id_{A^{op}}A&\leq\max\{\tau, \id_{B^{op}}B\},  \ \ \id_{B^{op}}B\leq l+p-1+\id_{A^{op}}A.\label{right-inj-dim}
    \end{align}
\end{Thm}

\begin{proof}
    For every finite dimension algebra $\Lambda$, we have $\id_\Lambda\Lambda=\sup_{N\in\modcat\Lambda}\rmp_\Lambda(N,\Lambda)$. The first inequality in (\ref{left-inj-dim}) follows by taking supremum over $X\in\modcat A$ in (\ref{p-X}) of Lemma~\ref{RX-B-Ext}. 

     Suppose $id_AA=e_A<+\infty$. For $U\in\modcat B$ and $0\leq j<p$. As shown in the proof of Lemma~\ref{RX-B-Ext}, each $A\otimes_BM_j$ has finite projective dimension over $A$. Since $\rmp_A(Z_U,A)\leq e_A$,  Lemma~\ref{FU-Z_U} and Lemma~\ref{fin-proj-dim-Ext} yield 
     $$\Ext_A^{i-r}(Z_U,A\otimes_BM_j)\cong\Ext_B^i(U,R(A\otimes_BM_j))=0, \ \ i>r+e_A.$$
     Applying the functor $\Hom_B(U,-)$ to the triangles~\eqref{rep-tri}. Starting at $M_p=0$, descending induction gives $\Ext^i_B(U,B)=0, i>r+e_A+p-1$. Therefore, $\rmp_B(U,B)\leq r+e_A+p-1.$ Taking the supremum over $U$ proves the second inequality in (\ref{left-inj-dim}). In particular, the left self-injective diemnsion of $A$ is finite if and only if of $B$ is finite.

     Since the opposite extension is bounded with the same $p,d_j,\tau$, and the roles of $r,\ell$ are interchanged. Then apply the (\ref{left-inj-dim}) to the opposite extension gives $(\ref{right-inj-dim})$. Finiteness of each of the two  right self-injective dimensions is therefore preserves separately. The assertion on symmetry follows.
\end{proof}

\bigskip

\noindent
{\bf Acknowledgments.}

The    authors   were supported by  the National Key R  $\&$ D Program of China (No. 2024YFA1013803)
   and    by Shanghai Key Laboratory of PMMP (No. 22DZ2229014).
     The first author thanks  the Chinese Scholarship Council  and Professor Alexander Zimmermann for making  possible  her stay in Amiens.

\bigskip

\noindent
{\bf Declaration of interests.}

The authors have no conflicts of interest to disclose.

\bigskip

\noindent
{\bf Data availability.}

No new data were created or analyzed in this study.

\bigskip

\noindent
{\bf Declaration of  AI  use}

 The main ideas and research strategy were developed by the authors. The authors used ChatGPT (OpenAI) to assist with drafting and revising the manuscript, exploring alternative approaches to proofs, constructing and checking examples, and examining mathematical arguments. All mathematical statements and proofs were independently verified by the authors, who take full responsibility for the content of this article.

\end{document}